\documentclass[11pt]{amsart}
\usepackage{a4wide}
\usepackage{amsthm,amsfonts,amsmath,mathrsfs,amssymb}
\usepackage{dsfont}
\usepackage[T1]{fontenc}
\usepackage[utf8]{inputenc}
\usepackage{fouriernc}
\usepackage[dvipsnames,usenames]{color}
\usepackage{xcolor}
\usepackage{soul,cancel}
\usepackage[shortlabels]{enumitem}
\usepackage[active]{srcltx}

\def\a{\alpha}		 		  \def\g{\gamma}
\def\d{\delta}		 \def\De{{\Delta}}	  \def\e{\varepsilon}
\def\la{\lambda}	 \def\om{\omega}	  
	 		  \def\t{\theta}
		 	  
\def\z{\zeta}		 		  

	 \def\C{{\mathbb C}}
\def\D{{\mathbb D}}	
	 \def\N{{\mathbb N}}
	 \def\R{{\mathbb R}}
\def\T{{\mathbb T}}

	 \def\cb{{\mathcal B}}

\def\ck{{\mathcal K}}	 	
	 	
\def\cp{{\mathcal P}}

\def\({\left(}		 \def\){\right)}
\def\pd{\partial}	 

\DeclareMathOperator{\re}{Re}
\DeclareMathOperator{\im}{Im}

\newtheorem{prop}{\sc Proposition}

\newtheorem{lem}{\sc Lemma}
\newtheorem{thm}{\sc Theorem}

\newtheorem{ex}{\sc Example}

\newtheorem{other}{\sc Theorem}				 
\newtheorem{otherp}[other]{\sc Proposition}	 

\begin{document}

\title{On extremal functions for the Krzy\.{z} conjecture}

\author[I. Efraimidis]{Iason Efraimidis}
\address{Departamento de Matem\'aticas, Universidad Aut\'onoma de
Madrid, 28049 Madrid, Spain}
\email{iason.efraimidis@uam.es}
\author[A. Llinares]{Adri\'an Llinares}
\address{Departamento de Matem\'aticas, Universidad Aut\'onoma de
Madrid, 28049 Madrid, Spain}
\email{adrian.llinares@uam.es}
\author[M.J. Mart\'{\i}n]{Mar\'{\i}a J. Mart\'{\i}n}
\address{Departamento de An\'alisis Matem\'atico, Universidad de La Laguna, 38200 San Crist\'obal de La Laguna, S/C de Tenerife, Spain} \email{maria.martin@ull.es}
\author[E.T. Sawyer]{Eric T. Sawyer}
\address{Department of Mathematics, McMaster University, Hamilton, Ontario   L8S 4K1, Canada} \email{erictsawyer@gmail.com}
\author[I. Uriarte-Tuero]{Ignacio Uriarte-Tuero}
\address{Department of Mathematics, Bahen Centre, University of Toronto, Toronto, Ontario M5S 2E4, Canada}
\email{ iuriarte@math.toronto.edu}
\author[D. Vukoti\'c]{Dragan Vukoti\'c}
\address{Departamento de Matem\'aticas, Universidad Aut\'onoma de
Madrid, 28049 Madrid, Spain} \email{dragan.vukotic@uam.es}
 \urladdr{http://www.uam.es/dragan.vukotic}
\date{December 31, 2026}


\begin{abstract}
We prove various new statements regarding the Krzy\.z conjecture, continuing earlier work by four of the authors. These results refer to the coefficients of extremal functions for the normalized problem. Our findings include an equivalent asymptotic formulation of the conjecture, a study of the boundary values of the Wiener symmetrization of extremal functions, coefficient inequalities for such functions obtained by variational methods, and new insights into the coefficient regions.
\par
We have included only results originally obtained without the help of AI. In some cases there are overlaps with several recent results by other authors but our methods often seem to be different from those typically  employed in the literature. In view of various recent announcements regarding important advances on the conjecture, we think that these methods may still deserve attention since perhaps they could be used in other related problems.
\end{abstract}
\maketitle

\section{Introduction}
\label{sect-intro}
We collect various facts about the Krzy\.z conjecture \cite{Kr}, a  problem in the theory of one complex variable studied since 1968. Our findings are primarily about the coefficients of its extremal functions. To the best of our knowledge, many of these facts are new; for some known results we give elementary proofs that may be of independent interest.
\par
This paper is a continuation of \cite{MSUV} and has been in preparation for a long time. The first two authors joined the project more recently. In the meantime, Agler and McCarthy have obtained a further advance relating the problem to an entropy conjecture for polynomials with all zeros on the unit circle \cite{AM}. Since the beginning of 2026, several new approaches to the problem have emerged. Also, spectacular recent advances in AI have begun to dramatically change the picture. For example, proofs in some particular cases have been announced \cite{W, X}.
\par
In his thesis work at the University of Toronto under the guidance of the fifth author, Sullivan F. MacDonald has independently obtained various partial advances \cite{M1}, including some overlaps with our work but using different methods. He has also proposed further approaches for attacking the conjecture, announcing some relevant results \cite{M2}. In view of this, we have agreed with MacDonald to make the present preprint and a slightly expanded version of his manuscript \cite{M1} simultaneously available on arXiv. In the meantime, \cite{M2} and \cite{ELMUV} have become available.
\par
Lei and Zhang \cite{LZ} announced an important breakthrough which should complete one step in a program towards proving the conjecture, based on \cite{AM}. More recently, a solution of the problem has been announced in a new paper by Zhang \cite{Z}, who states that he checked the original mathematical arguments, while also making use of AI tools. If confirmed after the usual refereeing process, this would complete the remaining step in the Agler-McCarthy program.
\par
Our results concern the structure of extremal functions and our approach is often quite different from those employed in the recent literature. We first recall the problem and relevant known results, and then summarize our findings.
\subsection{Statement of the Krzy\.z conjecture}
 \label{subsect-statem}
Consider two functions, $f$ and $g$, both analytic in the unit disc $\D$ and such that
\begin{equation}
 f=e^g, \quad	 f(z)= \sum_{j=0}^\infty a_j z^j, \quad g(z)= \sum_{j=0}^\infty b_j z^j.
 \label{eqn-exp-depend}
\end{equation}
The following recurrence relations are well known \cite{LS, MSUV} and easy to deduce:
\begin{equation}
 a_0=e^{b_0}, \qquad a_n = \sum_{k=0}^{n-1} \(1-\frac{k}{n}\)
 a_k b_{n-k} = \sum_{j=1}^{n} \frac{j}{n} a_{n-j} b_j, \ n\ge 1.
 \label{eqn-rec-rel-ab}
\end{equation}
The $n$-th coefficient of $f$ will be denoted by $a_n(f)$ whenever the specific function needs to be stressed or any confusion needs to be avoided, and likewise for $b_n(g)$, $n\ge 0$.
\par
If, in addition to \eqref{eqn-exp-depend}, we assume that $\re g<0$ in $\D$ (equivalently, $0<|f(z)|<1$ for all $z$ in $\D$), we will say that $f$ is an \textit{admissible function\/} and $g$ is an \textit{admissible exponent\/}. Denote by $\cb_\ast$ the class of all admissible functions $f$ in $\D$. For any $n\ge 1$, it makes sense to consider the value $ M_n = \sup \{|a_n(f)|\colon f\in\cb_\ast\}$.
\par
Note that, for any ordered pair $(\la,\mu)$ with $|\la|=|\mu|=1$, the function $f\in \cb_\ast$ if and only if $f_{\la,\mu}\in\cb_\ast$, where $f_{\la,\mu}(z)=\mu f(\la z)=\mu\sum_{j=0}^\infty \la^j a_j z^j$. Thus, by first choosing the appropriate value of $\mu$ we may assume from the start that $a_0>0$, and we choose the branch of the logarithm so that $g(0)=b_0=\log a_0<0$; next, choosing $\la$ conveniently, which does not affect the previously chosen $a_0$, this readily shows that
\begin{equation}
 M_n = \sup \{ \re a_n(f) \,\colon\,f\in\cb_\ast, \ a_0>0 \}.
 \label{eqn-extr-ref} 									
\end{equation}
We will refer to the extremal problem of determining \eqref{eqn-extr-ref} as the \textit{normalized Krzy\.z problem\/}. Throughout the paper, whenever an admissible function $f$ is normalized by $a_0>0$, we choose the branch of $g=\log f$ so that $b_0=\log a_0<0$. It can be shown by standard methods (involving normal families and Hurwitz's theorem) that an extremal function always exists, so the above supremum is actually a maximum. In fact, the zero function and the unimodular constants are excluded as limits of maximizing sequences since $M_n\ge 2/e$, as seen from \eqref{eqn-extr-fcn} below. For any normalized extremal function $f$, it is easily seen that $a_n(f)$ is actually real and positive. The celebrated \textit{Krzy\.z conjecture\/} \cite{Kr} states that $M_n=2/e$ and that the only extremal function normalized in this way is
\begin{equation}
 F_n(z) = e^{\frac{z^n-1}{z^n+1}} = \frac1{e}+\frac2{e} z^n +\ldots .
 \label{eqn-extr-fcn} 									
\end{equation}
In other words, the problem can be viewed as a domination principle:  the composition of the universal analytic covering map of the punctured disc with the $n$-fold branched covering of $\D$ dominates all admissible functions in terms of the size of the $n$-th coefficient.
\par
The main difficulty in solving the problem resides in the complexity of the region of the Taylor coefficients of all admissible functions. Much general information on the problem can be found in the papers \cite{HSZ, LS, Sz, MSUV}. For a version of this problem for more general $H^p$ spaces, \textit{cf.\/} \cite{HSZ, Br, Su}. Information on more general non-linear coefficient  extremal problems can be found in \cite{KhS, BK}; see also the recent preprint \cite{ILV}.
\par
\subsection{Some relevant known facts}
 \label{subsect-prev-find}
For the proofs of the Krzy\.z conjecture for $1\le n\le 5$, we refer the reader to \cite{HSZ, E, Sa, Sz} and the references therein. Recently, proofs (using AI and numerical tools) have been claimed in the particular cases $n=6, 7$; see \cite{W, X}.
\par
Horowitz \cite{Ho} obtained a bound on $M_n$, independent of $n$ and strictly smaller than one, and Ermers \cite[Theorem~2.4]{E} improved slightly the value of the constant; both are somewhat larger than $0.999$. To the best of our knowledge, there have been no published improvements on these bounds since the early 1990s.
\par
We list explicitly several further known results which will be used throughout the paper.
\par
The structure of extremal functions for the Krzy\.z problem has been known for some time: they must be singular inner functions with at most  $n$ atoms. Here is a precise formulation.
\begin{other} \label{thm-structure}
Let $n\ge 1$ and let $f(z)=\sum_{j=0}^\infty a_j z^j$ be a normalized extremal function for \eqref{eqn-extr-ref}, that is, $a_0>0$ and $a_n=M_n$. Then:
\begin{equation}
 f(z)= \displaystyle  e^{\sum_{j=1}^N r_j \frac{\a_j z + 1}{\a_j z - 1}},
 \qquad r_j> 0, \quad |\a_j|=1, \quad 1\le j\le N\le n.
 \label{eqn-struct} 									
\end{equation}
\end{other}
\noindent
In this representation the atoms will always be assumed to be distinct: $\a_j\neq \a_k$ whenever $j\neq k$. Any function of the form \eqref{eqn-struct}, whether or not it is extremal, will be called a \textit{candidate function\/}.
\par
Theorem~\ref{thm-structure} was first explicitly stated in this context  in \cite{HSZ}. Proofs of such principles based on Loewner chains can be traced back several decades in the literature on univalent functions. The result can also be deduced by the techniques from S. Khavinson's seminal work on extremal problems from the 1960s; an English translation is in \cite{KhS}. A proof based on the Herglotz representation is given in \cite[Theorem~2.2]{E} and one based on differentiation in \cite[Theorem~1]{Su}. For an alternative proof of a similar statement on more general coefficient functionals, based on an idea of D.E.~Marshall involving positive semidefinite Toeplitz forms, see the recent preprint \cite{ILV}.
\par
Agler and McCarthy \cite{AM} posed the so-called entropy conjecture for polynomials with all zeros on the unit circle and discovered its connection with the Krzy\.z conjecture. The proof of their conjecture
would imply the following fact: if every extremal function for \eqref{eqn-extr-ref} has the full number of atoms, that is, $N=n$ in the representation \eqref{eqn-struct}, then the Krzy\.z conjecture is true. Most recently, Lei and Zhang \cite{LZ} have announced a proof of the entropy conjecture. MacDonald proves in \cite{M1} that there exists an absolute constant $c>0$ such that $N\ge c n$ always holds.
\par
Different variational methods have been used to obtain information on the Taylor coefficients of extremal functions for \eqref{eqn-extr-ref} and on the relationships between them. Given an extremal function $f(z)=\sum_{j=0}^\infty a_j z^j$, $z\in\D$, we can associate with it the non-constant polynomial
\begin{equation}
 P(z) = a_n + 2 a_{n-1} z + \ldots + 2 a_1 z^{n-1} + 2 a_0 z^n.
 \label{eqn-polynom} 									
\end{equation}
We recall the following fact from the earlier papers \cite{HSZ, MSUV}. 
\begin{otherp} \label{prop-polyn}
Let $f(z)=\sum_{j=0}^\infty a_j z^j$ be a normalized extremal function for \eqref{eqn-extr-ref} with $N\le n$ atoms and let $P$ be the associated polynomial defined by \eqref{eqn-polynom}. Then
\begin{enumerate}[(a)]
\item
    \label{prop-polyn-a} $\re P\ge 0$ in $\overline{\D}$ (hence, $\re P > 0$ in $\D$).
\item
    \label{prop-polyn-b} Moreover, $\re P (\a_j)=0$ for $1\le j\le N$.
\item
    \label{prop-polyn-c} As a consequence,
\[
 \im \left\{ a_{n-1} \a_j + 2 a_{n-2} \a_j^2 + \ldots + n a_0 \a_j^n \right\} = \frac12 \im \left\{ ( z P^\prime (z)) \left|_{z=\a_j} \right. \right\} = 0, \qquad j\in\{1,\ldots,N\}.
\]
\end{enumerate}
\end{otherp}
We remark that part (c) is not mentioned in \cite{HSZ} but is implicit in \cite{MSUV}. It can be derived in more than one way, for example, by observing that the function $u$, given by $u(\t)=\re P(e^{i\t})$ is non-negative and attains its minimum zero at each $\t_j$, where $\a_j=e^{i\t_j}$, hence
\[
 0 = u^\prime (\t_j) = \re \left\{ ie^{i\t_j} P^\prime (e^{i\t_j}) \right\}  = - \im \left\{ e^{i\t_j}P^\prime (e^{i\t_j}) \right\}.
\]
\par
As a consequence of Proposition~\ref{prop-polyn}~\ref{prop-polyn-a}, \ref{prop-polyn-b}, one obtains the first part of the following statement, which was proved in \cite{HSZ} (see also \cite{MSUV}). The second part requires some additional work which constitutes part of the main theorem of \cite{MSUV}, where a number of equivalent characterizations were obtained.
\begin{other} \label{thm-coeff-ineq-eq}
Let $n\ge 1$ and let $f(z)=\sum_{j=0}^\infty a_j z^j$ be a normalized extremal function for \eqref{eqn-extr-ref}, that is, $a_0>0$ and $a_n=M_n$. Then:
\begin{enumerate}[(a)]
\item
    \label{thm-coeff-ineq-eq-a} $a_n\ge 2a_0$;
\item
    \label{thm-coeff-ineq-eq-a-b} Moreover, $a_n=2a_0$ if and only if $M_n=2/e$ and $f=F_n$.
\end{enumerate}
\end{other}
\par
We recall that establishing uniqueness of extremal functions would amount to proving the conjecture; \textit{cf.\/} \cite[Theorem~1, Part II]{MSUV}.
\par
For $n=1$ the conjecture, including the uniqueness of the normalized extremal function, is elementary; see \cite[Lemma~1]{MSUV}. Hence, in the proofs of Theorems~\ref{thm-wiener} and~\ref{thm-more-equiv} we may assume that $n\ge2$.
\par
\subsection{Summary of our results}
 \label{subsect-res-appr}
We first show that the coefficient bound in the conjecture is equivalent to its asymptotic form; see Section~\ref{sect-asympt-form}. More precisely, we observe in Theorem~\ref{thm-Mn-equiv} that $M_n=2/e$, for all $n\ge 1$ (as conjectured) if and only if $\limsup_{n\to\infty} M_n = 2/e$, if and only if $M_n = 2/e$ for all sufficiently large multiples $n=km$ of some positive integer $m$. A similar statement is also given for the full conjecture, including the uniqueness of the normalized extremal functions. Such results are simple to prove but we consider that they should be stated explicitly.
\par
The F. Wiener symmetrization $W_n f$ of $f$, defined by
\[
 W_n f(z) = \frac{1}{n} \sum_{j=0}^{n-1} f\( e^{(2\pi j i)/n} z\) = \sum_{j=0}^\infty a_{j n} z^{j n},
\]
has already been used in \cite{MSUV} and in other papers in the literature; \textit{e.g.\/}, in  \cite{BGI}. If applied to the exponent $g$ in $f=e^g$, it clearly preserves the property of having negative real part; however, if applied to $f$ itself, it preserves boundedness by one but not the non-vanishing property. It seems worth exploring some additional properties of the Wiener symmetrization, in particular extending the characterization in terms of inner functions given in \cite[Lemma~7]{BGI}. This is done in Section~\ref{sect-wiener}. We first give a simple example of a candidate function $f$ for which $W_2 f$ vanishes at some point of $\D$ (Example~\ref{ex-3}). For an arbitrary extremal function $f$, we show in Theorem~\ref{thm-wiener} that $f=F_n$ if and only if $W_n f$ is an inner function, and also if and only if $W_n f$ has boundary values of modulus one on a set of positive measure.
\par
In Section~\ref{sect-var-meth-diff} we use a variational method to obtain necessary conditions for the coefficients of any extremal function that have not been listed before in the literature, to the best of our knowledge. We also derive a coefficient differentiation formula (Lemma~\ref{lem-coeff-diff}).
\par
In Section~\ref{sect-coeff-region} we study the regions of possible coefficients. In Subsection~\ref{subsect-herglotz} we recall the Herglotz representation of admissible exponents, and in Subsection~\ref{subsect-coeff-region} we recall the Carath\'eodory--Toeplitz description of the set of all possible initial coefficients $(b_0,b_1,\ldots,b_n)$, $b_0<0$, of admissible exponents. In Subsection~\ref{subsect-circle-real-axis} we clarify some points mentioned in \cite{T} and \cite{HSZ} regarding the coefficient regions for the coefficients $b_n$ of $g$ and $a_n$ of $f$ (which are discs) when the coefficients $b_0$, \ldots, $b_{n-1}$ are fixed (Proposition~\ref{prop-circles}). In Subsection~\ref{subsect-coeff-ineq} we record a basic inequality and an identity for the coefficients, and we show that every extremal function satisfies $a_0\ge e^{-2n}$ (Proposition~\ref{prop-a0-lower}). In Subsection~\ref{subsect-exp-max-cand} we focus on some relevant properties of candidate functions. In the vein of \cite{MSUV} we obtain further conditions equivalent to the statement of the conjecture; some similar results (and some further ones) can be found in \cite{M1}. Such statements involve the coefficients and structure of extremal functions (Subsection~\ref{subsect-equiv-conject}). For example, Theorem~\ref{thm-more-equiv} shows that an extremal function $f$ coincides with $F_n$ if and only if it has exactly $N=n$ atoms and $\re b_n=2|b_0|$, and also if and only if $a_n b_0+a_0\re b_n\ge 0$.

\section{An asymptotic form of the conjecture}
 \label{sect-asympt-form}
Our first statement shows that both the coefficient bound in the Krzy\.z conjecture and the full conjecture admit equivalent asymptotic formulations. \par
We note that since $M_n\ge 2/e$ is obviously true for all $n$, the statement $\liminf_{n\to\infty} M_n \ge 2/e$ clearly holds, and thus $\limsup_{n\to\infty} M_n = 2/e$ is equivalent to $\lim_{n\to\infty} M_n = 2/e$. The first part of the statement below concerns the value of $M_n$. The second part concerns the full Krzy\.z conjecture, namely the value of $M_n$ and the extremal functions attaining it.

\begin{thm} \label{thm-Mn-equiv}
Let the supremum $M_n$ be defined as in \eqref{eqn-extr-ref}, and let $F_n(z)= e^{\frac{z^n-1}{z^n+1}}$.

\begin{itemize}
\item[(I)] The following statements are equivalent:
\begin{itemize}
\item[(a)] $\limsup_{n\to\infty} M_n = 2/e$.
\item[(b)] $M_n = 2/e$, for all $n\ge 1$.
\item[(c)] There exist positive integers $m$ and $k_0$ such that $M_{km}=2/e$ for all integers $k\ge k_0$.
\end{itemize}

\smallskip

\item[(II)] The  following statements are equivalent:
\begin{itemize}
\item[(a)] There exists a positive integer $n_0$ such that, for all $n\ge n_0$, $M_n=2/e$ and the unique extremal function is $F_n$.
\item[(b)] $M_n = 2/e$ and the unique extremal function is $F_n$, for all $n\ge 1$ (\textit{i.e.\/}, the full Krzy\.z conjecture holds).
\item[(c)] There exist positive integers $m$ and $k_0$ such that, for all integers $k\ge k_0$ and $n=km$, $M_n=2/e$ and the unique extremal function is $F_n$.
\end{itemize}
\end{itemize}
\end{thm}

\begin{proof}
We begin by proving part (I):
\par\medskip
\fbox{(b) $\Rightarrow$ (a)}\,, and \fbox{(b) $\Rightarrow$ (c)}\ are trivial. Thus, it suffices to show only two more implications.
\par\medskip
\fbox{(a) $\Rightarrow$ (b):} \ Assume that (b) does not hold. Then $M_k=2/e$ is not true for at least one $k\ge 1$.
\par
Since the supremum $M_k$ is attained, there exists an admissible function $f_k$ such that the $k$-th coefficient of $f_k$ is $A_k=2/e+\e$, for some $\e>0$. Then for every positive integer $m$ we can define the function $h_m$ by
$$
 h_m(z)=f_k(z^m)\,.
$$
Clearly, $h_m$ is a function bounded by one and zero-free in the unit disc, hence it is admissible, and its $k m$-th coefficient is $A_k$. Thus, $M_{k m}\ge 2/e+\e$. This holds for all positive integers $m$, showing that
$$
 \limsup_{n\to\infty} M_n \ge \dfrac{2}{e}+\e > \dfrac{2}{e}\,,
$$
hence (a) does not hold.
\par\smallskip
\fbox{(c) $\Rightarrow$ (b):} \ Assume condition (b) fails. Then there exist a positive integer $j$ and an admissible function $f_j$ whose $j$-th coefficient is strictly larger than $2/e$. Then, for every positive integer $l$, the same holds for the $j l$-th coefficient of the function $f_j(z^l)$, showing that $M_{j l}>2/e$. Taking $l=k_0 m$, with $m$ and $k_0$ as in (c), we get $M_{k m}>2/e$ for $k=j k_0\ge k_0$, which contradicts condition (c).
\par\bigskip
We now prove part (II).
\par
Observe first that in part (I) we already proved that the statements in part (II) regarding the value of $M_n$ are equivalent. Indeed, the statement in (II a) that for all positive integers $n \geq n_0$,  we have that $M_n = 2/e$, clearly implies condition (I a), and is clearly implied by condition (I b), and the statements regarding $M_n$ in (b) and (c) are identical in parts (I) and (II).

This means that in proving the equivalence of statements in part (II), we only need to prove the statements regarding the extremal function being $F_n$.

The implications \fbox{(b) $\Rightarrow$ (a)}\ and \fbox{(a) $\Rightarrow$ (c)}\ are trivial (for the latter, take $m=1$). Thus it remains to prove (c) $\Rightarrow$ (b).
\par\medskip
\fbox{(c) $\Rightarrow$ (b):} Assume (c) and let $h_j$ be an arbitrary extremal function for $M_j$. Since $M_j=M_{j k_0m}=2/e$, the function $h_j(z^{k_0m})$ is extremal for $M_{j k_0m}$. By (c), $h_j(z^{k_0m})=F_{j k_0m}(z)=F_j(z^{k_0m})$. Since the mapping $z\mapsto z^{k_0m}$ maps $\D$ onto itself, we have $h_j=F_j$.
\end{proof}
\par
Note that the above proof of part (I) actually shows that $M_{k m}\ge M_k$ for all $m\in\N$. Consequently, $\limsup_{n\to\infty} M_n\ge M_k$ for every $k\ge 1$, and we obtain the identity
\[
 \limsup_{n\to\infty} M_n = \sup_{n\ge 1} M_n.
\]
\smallskip

\section{On the F. Wiener symmetrization}
 \label{sect-wiener}
\par
Recall the definition of the Wiener symmetrization transform $W_nf$ of a function $f$ holomorphic in $\D$: if $f(z)=\sum_{k=0}^\infty a_k z^k$ and we fix an integer $n\ge 1$, consider a primitive $n$-th root of unity: $\om=e^{2\pi i/n}$. Then the \textit{Wiener transform\/} of $f$ is given by
\[
 W_n f(z)= \frac1{n} \sum_{k=0}^{n-1} f(\om^k z) = \sum_{k=0}^\infty a_{nk}  z^{nk}.
\]
It is easily checked that $W_n f(z)$ is of the form $H(z^n)$, where
\[
 H(z)=\sum_{k=0}^\infty a_{nk} z^k.
\]
If $\|f\|_\infty \le 1$ then also $\|W_n f\|_\infty \le 1$. The Wiener transform trick is sometimes also attributed to Littlewood and has also been used more recently in \cite{MSUV} and \cite{BGI}, among other papers, and in MacDonald's thesis work.
\par
The use of $W_n f$ would yield a proof of the conjecture if $W_n f$ also had the non-vanishing property of $f$. However, the behavior of $W_n f$ can differ from that of $f$. We illustrate this in the simplest case $n=2$. \par
On the one hand, a function in the class $\cb_\ast$ can have a non-vanishing (or even constant!) $W_2 f$. For example, it is easy to see that when $f(z)=\frac12 (1+z)$, we have $f\in\cb_\ast$ and $W_2 f\equiv \frac12$.
\par
Also, for the disc automorphism $f(z)=(z+a)/(1+az)$, $0<a<1$, which is a self-mapping of the disc onto itself but not a function in $\cb_\ast$, we have
$$
 W_2 f(z) = \frac{a (1 - z^2)}{1 - a^2 z^2}, \qquad W_2 f\in\cb_\ast.
$$
To illustrate the opposite behavior, a function $f$ in $\cb_\ast$ can have a vanishing $W_2 f$. This may occur even for a candidate function, as the following example shows.
\begin{ex} \label{ex-3}
Let $r$, $s>0$ with $s-r>\pi/2$ and
$$
 f(z) = e^{- r \frac{1+z}{1-z} - s \frac{1-z}{1+z}}.
$$
Using the standard notation for the half-plane mapping, $\ell (z) = \frac{1+z}{1-z}$, note that
$$
 \ell (-z) = \frac{1}{\ell (z)}, \qquad \ell (z) - \frac{1}{\ell (z)} = \frac{4 z}{1 - z^2}.
$$
Then, for $z\in\D$, we see that $W_2 f(z)=0$ is equivalent to
$$
 e^{-r \ell (z) - s/\ell (z)} = e^{\pi i -r/\ell (z) - s \ell (z)},
$$
which is the same as
$$
 r \( \ell (z) - 1/\ell (z)\) - s \( \ell (z) - 1/\ell (z)\) = \pi m i,
$$
equivalently,
$$
 (r - s) \frac{4 z}{1 - z^2} = \pi m i
$$
for some odd integer $m$.
It suffices to find a solution of this equation for $m=1$; that is, it suffices to solve the equation
$$
 \pi i z^2 + 4 (r-s) z - \pi i = 0
$$
in $\D$. Clearly, one solution of this quadratic equation, namely,
$$
 z = \frac{2 (s-r) - \sqrt{4 (s-r)^2 - \pi^2}}{\pi i}
$$
belongs to $\D$ under our assumptions.
\end{ex}
\par
It seems relevant to continue studying the properties of $W_n f$ in order to better understand the conjecture. In what follows, we will display further conditions involving the Wiener transform that are equivalent to the statement of the Krzy\.z conjecture. First observe that the Wiener transform also makes sense in a more general context: it can be defined almost everywhere for any integrable function on the unit disc with respect to area measure. It can likewise be defined almost everywhere for any $f\in L^1(\T,dm)$, where $dm(t)=dt/(2\pi)$ is the normalized arc length measure on $\T$.
\par
The following result has a different flavor from the conditions on the $n$-th Wiener symmetrization of $f$ that were proved to be equivalent to the conjecture in \cite[Theorem~1]{MSUV}. Let $\om=e^{2\pi i/n}$ be a primitive $n$-th root of unity. First observe that for any candidate function as in \eqref{eqn-struct} and, in particular, for any extremal function, the boundary values $f(\z)$ exist as radial limits  for all $\z\in\T$: they have modulus one except at the $N$ points $\overline{\a_1}$, \ldots, $\overline{\a_N}$, where they are equal to zero. Thus, the boundary values
$$
 W_n f(\z) = \frac{1}{n} (f(\z)+f(\om \z)+\ldots+f(\om^{n-1}\z))
$$
exist for all $\z\in\T$.
\par
\begin{thm} \label{thm-wiener}
Fix an integer $n\ge 1$ and let $f$ be an extremal function for the problem \eqref{eqn-extr-ref}. Then the following statements are equivalent:
\begin{itemize}
\item[(a)]
$f(z)=F_n(z)=e^{\frac{z^n-1}{z^n+1}}$;
\item[(b)]
$W_n f$ is an inner function;
\item[(c)]
$W_n f$ has boundary values of modulus one on some subset of $\T$ of positive measure;
\item[(d)]
There exist $p\in [1,\infty)$ and $G\in L^q(\T,dm)$, $1/p+1/q=1$,  such that $\|G\|_q=1$ and
$$
 \left| \int_\T f(\z) \overline{W_n G(\z)} dm(\z) \right| \ge 1.
$$
\end{itemize}
\end{thm}
\begin{proof}
\par\medskip
\fbox{(a) $\Rightarrow$ (b):} \ Trivial, since $W_n f=f$ in this case. \par\medskip
\fbox{(b) $\Rightarrow$ (c):} \ Obvious.
\par\medskip
\fbox{(c) $\Rightarrow$ (a):} \ Let $\z\in\T$ be such that $|W_n f(\z)|=1$. Since $f$ has the form \eqref{eqn-struct}, the values $f(\z)$, $f(\om\z)$, \ldots, $f(\om^{n-1}\z)$ exist. Moreover,
$$
 |f(\z)|\le 1, \quad |f(\om \z)|\le 1, \ldots, \quad |f(\om^{n-1}\z)|\le 1,
$$
so it readily follows from the definition of $W_n f(\z)$ that all these values $f(\om^j \z)$ have modulus one and the same argument, hence
$$
 f(\z)=f(\om \z)=\ldots=f(\om^{n-1}\z)
$$
and, thus, $W_n f(\z)=f(\z)$.
\par
Next, if there is a set $E\subset\T$ such that $m(E)>0$ and $|W_n f(\z)|=1$ for all $\z\in E$, the previous reasoning implies that $W_n f(\z) = f(\z)$ for all $\z\in E$. By the standard theorem of F. and M. Riesz (see, \textit{e.g.\/} Theorem~2.2 and the comment after it in \cite{DH}), the bounded analytic functions $W_n f$ and $f$ must coincide in $\D$. Hence $a_k=0$ whenever $k$ is not a multiple of $n$; in particular, $a_1=\ldots=a_{n-1}=0$, and therefore $f=F_n$ by \cite[Theorem~1]{MSUV}.
\par\medskip
\fbox{(d) $\Rightarrow$ (b):} \ Assume there exists a function $G$ as claimed and let $\frac{1}{p} + \frac{1}{q} = 1$. By rotational invariance of our integrals over $\T$, we have
\[
 \int_\T f(\z) \overline{W_n G(\z)} \, dm(\z) = \int_\T W_n f(\z) \overline{G(\z)} \, dm(\z).
\]
Now, by H\"older's inequality and since $\|G\|_q=1$, we obtain
\[
 1 \le \left| \int_\T W_n f(\z) \overline{G(\z)} \, dm(\z) \right| \le \| W_n f \|_p \le \| W_n f \|_\infty \le 1.
\]
It follows that $\| W_n f \|_\infty = \| W_n f \|_p =1$, which forces $W_n f$ to be inner.
\par\medskip
\fbox{(a) $\Rightarrow$ (d):} \ Since (a) implies that $W_n f = f$ and $\|f\|_2=1$ (as $f$ is inner), we can take $p=q=2$ and $G = f$.
\end{proof}
\par
We should stress that the above result is closely related to \cite{BGI}. Since every extremal function $f$ is inner, the implication (b) $\Rightarrow$ (a) follows also from \cite[Lemma~7]{BGI}, which yields $W_n f=f$, and \cite[Theorem~1]{MSUV} (the case $n=1$ being trivial). The authors of \cite[Theorem~1]{BGI} prove, as part of a more general result, that $\|W_n f\|_\infty\le \|f\|_\infty$. They also characterize equality in the corresponding inequality for the $H^p$ norms when $p\in (1,\infty)$; the same characterization does not hold for $p=\infty$, as shown by their Example~6.
\par
The argument that yields $W_n f=f$ under condition (c) in the proof of Theorem~\ref{thm-wiener} applies to any $f\in H^\infty$ with $\|f\|_\infty\le 1$, using the almost everywhere defined boundary values. The positive measure assumption in (c) is stronger, in general, than the equality $\|W_n f\|_\infty=1$. For $n\ge 2$, the assumption that $|W_n f(\z)|=1$ at a single point $\z$ on the unit circle does not, by itself, single out $F_n$ among the functions of the form $e^{(B+1)/(B-1)}$ with $B$ a finite Blaschke product. To see this, it suffices to consider functions of this form
with $W_n f(1)=1$. This condition is equivalent to $f(\om^j)=1$ for $1\leq j \leq n$ as in the proof of (c)$\Rightarrow$ (a) in Theorem \ref{thm-wiener}. In turn, this is equivalent to
$$
 B(\om^j) = \frac{2k_j\pi i+1}{2k_j\pi i-1}, \qquad 1\leq j \leq n,
$$
for some $k_j \in \mathbb{Z}$, where $B$ is the Blaschke product that appears in the expression for the function $f = e^{(B+1)/(B-1)}$; see, \textit{e.g.\/} equation (7) in \cite{MSUV}. Observe that these conditions do not force the expected conclusion $B(z)=-z^n$, as one sees by choosing the $k_j$ not all equal. In fact, by a theorem of Jones and Ruscheweyh, it is possible to interpolate with a Blaschke product of degree at most $n-1$ between two arbitrary $n$-tuples on $\T$ (the interpolation nodes being distinct); see \cite[\S 7.5]{GMR} and \cite[Theorem~1]{KN}. Note that this observation does not rule out the possibility that the single-point condition suffices for extremal functions.

\section{Variational methods and coefficient differentiation}
 \label{sect-var-meth-diff}
It is possible to obtain information on the coefficients of extremal functions by variational methods. This also amounts to differentiation, which will be discussed further. We divide this section into two subsections.
\subsection{Some variational methods}
 \label{subsect-var-meth}
Variational arguments typically yield necessary conditions for extremality, but do not by themselves establish that an extremum is global. Such questions have been treated systematically in MacDonald's thesis work in progress. Still, variational methods yield useful information which, in all cases, seems to support the conjecture.
\par
We recall the following result \cite{HSZ, MSUV} which was obtained by variational methods. We will now use it to deduce some further statements that were not listed in the earlier literature, to the best of our knowledge.
\begin{otherp} \label{prop-var}
Let $n>1$ and let $f$ and $g$ be as in \eqref{eqn-exp-depend}. In addition to this, assume that $f$ is an extremal function for \eqref{eqn-extr-ref}. Recall that then, as observed earlier, $a_n$ is real and $a_n>0$. Then
\begin{enumerate}[(a)]
\item \label{prop-var:a}
    If $u$ is an arbitrary analytic function with negative real part in $\D$ and $u(z)=\sum_{k=0}^\infty c_k z^k$, then
$$
 \re \{a_n c_0 + a_{n-1} c_1 + \ldots + a_0 c_n\} \le 0.
$$
\item \label{prop-var:b}
For $u=g$, we have
\begin{equation}
 \re \{a_n b_0 + a_{n-1} b_1 + \ldots + a_0 b_n\} = 0.
 \label{eqn-cond-coeff}
\end{equation}
\end{enumerate}
\end{otherp}
\par
We collect a reformulation of the familiar inequality $a_n\ge 2a_0$ and a couple of further consequences of this result that were not mentioned in \cite{MSUV} or in other papers.
\par\smallskip
\begin{prop}
 \label{prop-var-imagin}
Let $n>1$ and let $f(z)=\sum_{j=0}^\infty a_j z^j$ be an extremal function for \eqref{eqn-extr-ref}. Then the following statements hold. \begin{enumerate}[(a)]
\item \label{prop-var-imagin:a}
If $u$ is an arbitrary analytic function with negative real part in $\D$ and $u(z)=\sum_{k=0}^\infty c_k z^k$, then
\[
 \re \left\{ a_n c_0 + a_0 c_n  \right\} \leq 0.
\]
\item \label{prop-var-imagin:b}
When $g$ and its coefficients are as in \eqref{eqn-exp-depend}, then for any $m\in \{1,2,\ldots,n-1\}$ we have
\begin{equation}
 \re \left\{ a_{n-1} b_1 (1-\om^m) + a_{n-2} b_2 (1-\om^{2 m}) + \dots + a_1 b_{n-1} (1-\om^{(n-1) m}) \right\} \ge  0,
 \label{eqn-roots}
\end{equation}
where, as before, $\om=e^{2\pi i/n}$ is a primitive $n$-th root of unity.
\item \label{prop-var-imagin:c}
When $g$ and its coefficients are as in \eqref{eqn-exp-depend}, then
\begin{equation}
 \im a_{n-1} \im b_1 + \im a_{n-2} \im b_2  + \dots + \im a_1 \im b_{n-1} \le 0.
 \label{eqn-imagin}
\end{equation}
\end{enumerate}
\end{prop}
\begin{proof}
(a) Note that $\re W_n u<0$ in $\D$ and $W_n u(z)=c_0+c_n z^n+\ldots$ and apply Proposition~\ref{prop-var}~\ref{prop-var:a} to the exponent $W_n u$ instead of $u$. We remark that, for $a_n,a_0>0$, statement (a) is equivalent to the inequality $a_n\ge 2a_0$ in Theorem~\ref{thm-coeff-ineq-eq}: the latter implies (a) by Carath\'eodory's lemma $|c_n|\le -2\re c_0$, and conversely (a) implies the inequality by taking $u(z)=(z^n-1)/(z^n+1)$.
\par\smallskip
(b) Observe that
\[
 g_m(z)=g(\om^m z)=b_0 + b_1 \om^m z+ \ldots + b_{n-1} \om^{(n-1) m} z^{n-1} + b_n z^n + \ldots
\]
is again an admissible exponent. Then apply Proposition~\ref{prop-var}~\ref{prop-var:a} with $u=g_m$ to obtain
\[
 \re \{a_n b_0 + a_{n-1} b_1 \om^m + \ldots + a_1 b_{n-1} \om^{(n-1) m} + a_0 b_n\} \le 0
\]
and then subtract the above inequality from \eqref{eqn-cond-coeff} in Proposition~\ref{prop-var}~\ref{prop-var:b} to obtain the desired conclusion.
\par\smallskip
(c) Let us write \,$g^*(z) = \overline{g(\overline{z})} = \sum_{j=0}^\infty \overline{b_j} z^j$. Note that $g^*$ is an admissible exponent. Taking into account that $f$ is extremal and $a_0$, $b_0$, and $a_n$ are all real, Proposition~\ref{prop-var}~\ref{prop-var:a} yields
$$
  \re \left\{ a_n b_0  + \overline{a_{n-1}} b_1 + \ldots +  \overline{a_1} b_{n-1} + a_0 b_n \right\} = \re \left\{ a_n b_0 + a_{n-1} \overline{b_1} + \ldots + a_1 \overline{b_{n-1}} + a_0 \overline{b_n}  \right\}  \le 0.
$$
Since $f$ is extremal, we know by Proposition~\ref{prop-var}~\ref{prop-var:b} that
$$
 \re \{a_n b_0 + a_{n-1} b_1 + \ldots + a_1 b_{n-1} + a_0 b_n\} = 0.
$$
Hence, after subtracting this equality from the previous inequality we obtain
$$
 \re \left\{ (\overline{a_{n-1}} - a_{n-1}) b_1 + \ldots + (\overline{a_1} - a_1) b_{n-1} \right\} \le 0.
$$
In view of $\overline{a} - a = -2 i \im a$ and $\re \{- i b\} = \im b$, this yields
$$
 \im a_{n-1} \im b_1 + \im a_{n-2} \im b_2  + \dots + \im a_1 \im b_{n-1} \le 0,
$$
as claimed.
\end{proof}
\par
Note that both \eqref{eqn-roots} and \eqref{eqn-imagin} are clearly satisfied as equalities by the coefficients of the purported extremal function $F_n$, for which $b_1=\ldots=b_{n-1}=a_1=\ldots=a_{n-1}=0$. These equalities are consistent with the Krzy\.z conjecture. Note also that summing \eqref{eqn-roots} over $m=1,\ldots,n-1$ and using \eqref{eqn-cond-coeff} yields $a_n b_0+a_0\re b_n\le 0$, as also follows from (a) with $u=g$. Equality in this inequality is equivalent to condition (h) in Theorem~\ref{thm-more-equiv} below. \par\smallskip
\subsection{Coefficient dependence: polynomial differentiation}
 \label{subsect-coeff-dep-diff}
The calculations that follow in this subsection are purely algebraic, based only on the exponential relation $f=e^g$. They are obviously independent of the context of extremal problems and are valid for general non-vanishing analytic functions $f=e^g$. From \eqref{eqn-rec-rel-ab} one obtains  inductively that
\begin{equation}
 a_n = a_0\,P_n(b_1,b_2,\ldots,b_n), \qquad n\ge 1,
 \label{eqn-polyn-Pn}
\end{equation}
where $P_n$ is a polynomial of $n$ complex variables with real and positive coefficients \cite{MSUV}, hence clearly $a_n$ is a holomorphic function of $(b_0,\ldots,b_n)$. Dividing both sides of \eqref{eqn-polyn-Pn} by $a_0$ and applying the formula successively for the values $1$, $2$,\ldots, $n$, from \eqref{eqn-rec-rel-ab} we get immediately that $P_0=1$ and
\begin{equation}
 P_n = \sum_{j=1}^{n} \frac{j}{n} P_{n-j} b_j = P_n^*  (b_1,\ldots,b_{n-1}) + b_n, \qquad \ n\ge 1.
 \label{eqn-rec-rel-Pn}
\end{equation}
In particular, we already know that
\begin{equation}
 P_1 = b_1, \quad P_2 = \frac{b_1^2}{2} + b_2, \quad P_3 =  \frac{b_1^3}{6} + b_1 b_2 + b_3 , \quad
 P_4 = \frac{b_1^4}{24} + \frac{b_1^2 b_2}{2} + b_1 b_3 + \frac{b_2^2}{2} + b_4 .
 \label{eqn-ind-form}
\end{equation}
An explicit formula for $P_n$ is given in \cite[formula~(17)]{LS}.
\begin{otherp} \label{prop-coeff-fla}
For every $n\ge 1$ we have
\[
 P_n(b_1,b_2,\ldots,b_n) = \sum_{k_1+2 k_2 + \ldots + n k_n = n, 0\le k_j \le n} \frac{b_1^{k_1} b_2^{k_2} \ldots b_n^{k_n}}{k_1! k_2! \ldots k_n!}.
\]
\end{otherp}
The formula given in \cite{MSUV} was not as precise; the correct powers were given, together with a proof that all the coefficients are positive. We only noticed that the above formula holds after the publication of \cite{MSUV} and then discovered the contents of the survey \cite{LS}.
\par
Some easy computations one can carry out for the initial values of $n$ and $k$ from \eqref{eqn-ind-form} are readily generalized to obtain the following statement.
\begin{lem} \label{lem-coeff-diff}
Considering each polynomial $P_n$ as a formal function of the variables $b_1$, \ldots , $b_n$, we have
\begin{equation}
 \frac{\pd P_n}{\pd b_k} = P_{n-k} (b_1,\ldots,b_{n-k}), \quad k=1,2,\ldots, n,
 \label{eqn-deriv-fla}
\end{equation}
where $P_0=1$. In other words, if $f=e^g$ with the coefficients as above, considering the coefficient $a_n$ as a function of the variables $b_0$,\ldots,$b_n$, we have
\begin{equation}
 \frac{\pd a_n}{\pd b_k} = a_{n-k} , \quad k=0,1,\ldots, n.
 \label{eqn-eqn-deriv-fla-clean}
\end{equation}
\end{lem}
\begin{proof}
For $k=0$, \eqref{eqn-eqn-deriv-fla-clean} is immediate from \eqref{eqn-polyn-Pn} since $a_0=e^{b_0}$. For $1\le k\le n$, clearly \eqref{eqn-deriv-fla} implies \eqref{eqn-eqn-deriv-fla-clean}, and either formula can be proved in several ways, for example, from the explicit formula for the coefficients spelled out in Proposition~\ref{prop-coeff-fla}. Here we give a direct proof of \eqref{eqn-deriv-fla} by induction, using only the recurrence \eqref{eqn-rec-rel-Pn}.
\par
It is clear from \eqref{eqn-ind-form} that $\frac{\pd P_1}{\pd b_1} = 1 = P_0$. Now let $n\ge 2$ and assume that $\frac{\pd P_m}{\pd b_k} = P_{m-k}$ holds for $1\le k\le m<n$. For $k=n$, it follows directly from $P_n=P_n^*+b_n$ in \eqref{eqn-rec-rel-Pn} that $\frac{\pd P_n}{\pd b_n}=1=P_0$. Thus we only need to show that $\frac{\pd P_n}{\pd b_k} = P_{n-k}$ for $1\le k<n$.
\par
Taking into account that the variables $b_j$ are independent of each other and also that $P_m$ depends only on the variables $b_k$ with $1\le k\le m$, we have
$$
 \frac{\pd b_m}{\pd b_k} \,=\, \left\{\begin{array}{ll}
 1, & \quad\mbox{if \qquad $m=k$} \smallskip
\\
 0, & \quad\mbox{if \qquad $m\neq k$},
\end{array}
\right.
\qquad \frac{\pd P_{n-j}}{\pd b_k} \,=\, \left\{\begin{array}{ll}
 P_{n-k-j}, & \quad\mbox{if \qquad $j\le n-k$} \smallskip
\\
 0, & \quad\mbox{otherwise}.
\end{array}
\right.
$$
Applying \eqref{eqn-rec-rel-Pn} first for $n$ and then for $n-k$ instead of $n$, we obtain
\begin{eqnarray*}
 \frac{\pd P_n}{\pd b_k} &=& \sum_{j=1}^{n} \frac{j}{n} \frac{\pd (P_{n-j} b_j)}{\pd b_k}  =  \sum_{j=1}^{n-k} \frac{j}{n} P_{n-k-j} b_j + \frac{k}{n} P_{n-k}
\\
 &=& \frac{n-k}{n} P_{n-k} + \frac{k}{n} P_{n-k} = P_{n-k},
\end{eqnarray*}
which proves the statement.
\end{proof}
\par
S.F.~MacDonald in his thesis work \cite{M1} has independently observed this identity. He gives the following elegant argument for proving it: differentiating $f(z)=\exp(\sum_{j=0}^\infty b_jz^j)$ with respect to $b_k$, the chain rule gives $\pd f/\pd b_k=z^kf$, and comparing Taylor coefficients yields \eqref{eqn-eqn-deriv-fla-clean}.

\section{Coefficient regions}
 \label{sect-coeff-region}
In this section we describe the regions of initial coefficients of admissible exponents and prove several statements about them. We first recall the Herglotz representation, which will be used throughout the rest of the paper.

\subsection{The Herglotz representation}
 \label{subsect-herglotz}
Let $g$ be an admissible exponent with $b_0<0$, and write
\[
 t=-b_0=|b_0|>0, \qquad a_0=e^{-t}.
\]
Since $-g$ has positive real part and $-g(0)=t$ is real, the Herglotz formula (see, \textit{e.g.\/}, \cite[Section~1]{DH}), slightly rewritten in a way more convenient for our purpose, yields
\begin{equation}
 g(z) = - \int_{\T}\frac{1+\a z}{1-\a z}\,d\mu(\a),
 \label{eqn-herglotz}
\end{equation}
where $\mu$ is a positive Borel measure on $\T$ with $\mu(\T)=t$. Conversely, every positive measure $\mu\neq 0$ on $\T$ defines an admissible exponent by \eqref{eqn-herglotz}. We call $\mu$ the \textit{Herglotz measure\/} of $g$. We shall also use the normalized measure $\mu_t:=\mu/t$, which is a probability measure on $\T$. A special case of \eqref{eqn-herglotz} is the exponent $g=\log f$ of any candidate function $f$ as in \eqref{eqn-struct}, when we simply have $\mu=\sum_{j=1}^N r_j\d_{\a_j}$, where $\d_\a$ denotes the unit mass concentrated at the point $\a$. With the kernel used in \eqref{eqn-herglotz}, an atom at $\a_j$ corresponds to a singularity of $f$ at $\overline{\a_j}$. From the well-known power series expansion:
$$
 \frac{1+\a z}{1-\a z}=1+2\sum_{k=1}^\infty \a^k z^k, \qquad z\in\D,
$$
we obtain
\begin{equation}
 b_0=-t, \qquad b_k=-2\int_{\T}\a^k\,d\mu(\a), \quad k\ge 1,
 \label{eqn-bk}
\end{equation}
which for a candidate function reduces to
\begin{equation}
 b_0=-\sum_{j=1}^N r_j, \quad b_1=-2\sum_{j=1}^N r_j \a_j, \quad b_2=-2\sum_{j=1}^N r_j \a_j^2, \quad \ldots, \quad b_n=-2\sum_{j=1}^N r_j \a_j^n.
 \label{eqn-b-coeffs} 									
\end{equation}
These formulas will be used repeatedly in the sequel.
\par
We also recall the well-known Carath\'eodory lemma for functions with positive real part in the disc \cite[Section~2.5]{D}, which is readily deduced from \eqref{eqn-bk}:
\begin{equation}
 |b_k|\le 2t, \qquad k\ge 1.
 \label{eqn-car-l}
\end{equation}

\subsection{Description of the coefficient regions}
 \label{subsect-coeff-region}
The \textit{Carath\'eodory class\/} $\cp$ is the set of all functions  $p(z)=1+c_1z+c_2z^2+\ldots$ analytic in $\D$ with $\re p>0$.
For $n\ge 1$, let $\ck_n$ denote the set of all $c=(c_1,\ldots,c_n)\in\C^n$ which are the initial coefficients of some $p\in\cp$. Note that $g$ is an admissible exponent for the Krzy\.z problem with $b_0<0$ if and only if $p=g/b_0$ belongs to $\cp$, so that $c_k=b_k/b_0$. By the Herglotz representation, $c\in\ck_n$ if and only if $c_k=2\int_\T\a^k\,d\mu_t(\a)$, $1\le k\le n$, for some probability measure $\mu_t$ on $\T$. Clearly, $\ck_n$ is a convex set. It is also compact, being the image of the weak-star compact set of probability measures on $\T$ under a continuous linear map. The following classical theorem describes $\ck_n$ explicitly.
\begin{other}[Carath\'eodory--Toeplitz] \label{thm-CT}
Let $n\ge 1$, let $c=(c_1,\ldots,c_n)\in\C^n$, and let
\[
 \Gamma(c)=(\g_{j-k})_{j,k=0}^n, \qquad \g_0=2, \quad \g_m=c_m, \quad \g_{-m}=\overline{c_m} \quad (1\le m\le n),
\]
be the associated $(n+1)\times(n+1)$ Hermitian Toeplitz matrix. Then the following statements hold.
\begin{enumerate}[(a)]
\item \label{thm-CT-a}
$c\in\ck_n$ if and only if $\Gamma(c)$ is positive semidefinite.
\item \label{thm-CT-b}
$c$ is an interior point of $\ck_n$ if and only if $\Gamma(c)$ is positive definite, that is, if and only if $\Gamma(c)$ is positive semidefinite and $\det\Gamma(c)>0$. In this case there are infinitely many functions $p$ with $\re p>0$ in $\D$ and $p(z)=1+c_1z+\ldots+c_nz^n+\ldots$.
\item \label{thm-CT-c}
$c\in\pd\ck_n$ if and only if $\Gamma(c)$ is positive semidefinite and $\det\Gamma(c)=0$. In this case, the rank $N$ of $\Gamma(c)$ satisfies $1\le N\le n$, and there is exactly one function $p$ with $\re p>0$ in $\D$ and $p(z)=1+c_1z+\ldots+c_nz^n+\ldots$, namely
\[
 p(z)=\sum_{j=1}^N \frac{r_j}{t}\,\frac{1+\a_j z}{1-\a_j z}, \qquad r_j>0, \quad \sum_{j=1}^N r_j=t,
\]
with $N$ distinct points $\a_1$, \ldots, $\a_N$ of $\T$, where $t>0$ and the numbers $r_j$ are the masses of the Herglotz measure $\mu$ of the corresponding admissible exponent $g=-tp$. In other words, the representing measure $\mu_t=\mu/t$ is unique and is supported on exactly $N\le n$ points.
\end{enumerate}
\end{other}
\par
Theorem~\ref{thm-CT} goes back to Carath\'eodory and Toeplitz. For complete proofs we refer the reader to \cite[Section~IV.7, Theorems~IV.22--IV.24]{T}, and to \cite[Chapter~4]{GS}, where the result appears in the context of the trigonometric moment problem.
For the convenience of the reader we indicate why the necessity in (a) and the description of the boundary points in (c) hold, since the argument explains the role of the atoms. If $c\in\ck_n$ and $\mu_t$ is a probability measure as above, then $\g_m=2\int_\T\a^{m}\,d\mu_t(\a)$ for all $|m|\le n$ (with $\a^{-m}=\overline{\a}^{\,m}$ on $\T$), hence for every $h=(h_0,\ldots,h_n)\in\C^{n+1}$ we have
\begin{equation}
 \sum_{j,k=0}^n\g_{j-k}\,h_j\overline{h_k}=2\int_\T\Bigl|\sum_{j=0}^n h_j\a^{j}\Bigr|^2d\mu_t(\a)\ge 0.
 \label{eqn-toeplitz-form}
\end{equation}
Thus $\Gamma(c)$ is positive semidefinite. Moreover, the form \eqref{eqn-toeplitz-form} vanishes at some $h\neq 0$ if and only if $\mu_t$ is concentrated on the zero set of the non-trivial polynomial $\sum_{j=0}^n h_j\a^{j}$ of degree at most $n$, which has at most $n$ points on $\T$. Hence, when $\Gamma(c)$ is singular, every representing measure is concentrated on one fixed set of at most $n$ points, determined by any vector $h\neq 0$ such that $\overline{h}$
is in the kernel of $\Gamma(c)$, and its masses $r_j/t$ are then uniquely determined by the linear system $\sum_j r_j=t$, $\sum_j r_j\a_j^k=tc_k/2$, whose matrix is of Vandermonde type. A measure with its mass concentrated on $N\le n$ points produces a matrix of rank $N$ in \eqref{eqn-toeplitz-form}. Finally, the remaining statements in (b) and (c) follow from (a): if $\Gamma(c)$ is positive definite, so is $\Gamma(\tilde c)$ for all $\tilde c$ close to $c$, while if $\Gamma(c)$ is singular, the matrix $\Gamma((1+\e)c)=(1+\e)\Gamma(c)-2\e I$ fails to be positive semidefinite for every $\e>0$, so that $(1+\e)c\notin\ck_n$.
\par
In terms of the coefficients of $g$, with $c_k=b_k/b_0$, we consider, for $0\le k\le n$, the $(k+1)\times(k+1)$ Toeplitz matrices $\Gamma_k:=\Gamma(c_1,\ldots,c_k)$, where $\Gamma_0$ is the $1\times 1$ matrix $(2)$, so that $\Gamma(c)=\Gamma_n$, together with the matrices
\begin{equation}
 H_{k} =\left[
\begin{array}{cccc}
2b_{0} & b_{1} & \cdots & b_{k} \\
\overline{b_{1}} & 2b_{0} & \cdots & b_{k-1} \\
\vdots & \vdots & \ddots & \vdots \\
\overline{b_{k}} & \overline{b_{k-1}} & \cdots & 2b_{0}
\end{array}
\right], \qquad \De_k:=\det H_k, \qquad 0\le k\le n,
 \label{eqn-Hn}
\end{equation}
where $H_0=[2b_0]$. It is easily checked that $H_k=b_0\,\overline{\Gamma_k}$. The condition $c\in\ck_n$ means that $H_n$ is negative semidefinite.
\par
Every admissible exponent $g$ can be identified with the sequence of its Taylor coefficients $(b_k)_{k=0}^\infty$. Now for the Krzy\.z problem for the $n$-th coefficient \eqref{eqn-extr-ref} only the initial coefficients $(b_0, b_1, \ldots, b_{n-1}, b_n)$ matter. Note that, on the one hand, the Toeplitz form that corresponds to this $(n+1)$-tuple is negative semidefinite. On the other hand, if we have such an $(n+1)$-tuple with $b_0<0$, by a theorem of Carath\'eodory and Toeplitz we can produce an admissible exponent that has exactly these initial coefficients.

\subsection{Fixing all initial coefficients but one}
 \label{subsect-circle-real-axis}
For the convenience of the reader, in the following argument we expand upon the exposition in \cite[Section~IV.7]{T}, which is somewhat terse. We also add some observations not contained in the monograph mentioned.

Part of the following statement regarding the discs as coefficient regions is contained in \cite[Theorem~3]{HSZ}. Our proof is different and brings into the picture the positive semidefinite Toeplitz forms.

\begin{prop}
 \label{prop-circles}
Let $n>1$ and let $f$ and $g$ be as in \eqref{eqn-exp-depend}, and assume that the coefficients $b_0<0$, $b_1$, \ldots, $b_{n-1} \in\C$ are all fixed, and that they are the initial coefficients of some admissible exponent. Note that then the coefficients $a_0>0$, $a_1$, \ldots, $a_{n-1}$ are also all fixed due to exponential dependence \eqref{eqn-rec-rel-ab}.
\par
The set of all values $b_n$ for which $(b_0,b_1,\ldots,b_n)$ can be extended to the Taylor coefficients of an admissible exponent is a closed disc $D_b$, and the corresponding set of values of $a_n$ is a closed disc $D_a$ (both discs reduce to a single point when $b_0$, \ldots, $b_{n-1}$ are the initial coefficients of a candidate function with fewer than $n$ atoms). When $D_b$ is not a single point, the value of $b_n$ for which $\re a_n$ is maximized is the point with the largest real part on the circle $C_b$, the boundary of the disc $D_b$.
\par
If, moreover, $b_0$, \ldots, $b_{n-1}$ are the initial coefficients of the exponent of an extremal function for \eqref{eqn-extr-ref}, then the disc $D_a$ is centered on the real axis.
\end{prop}
\begin{proof}
Let $H_n$ be the matrix \eqref{eqn-Hn} associated with $g$ in the Carath\'eodory--Toeplitz theorem; see Subsection~\ref{subsect-coeff-region} and \cite[Section~IV.7]{T}. Viewing $\De_n=\det H_{n}$ as a function of the variable $b_{n}$ and
its conjugate $\overline{b_{n}}$, as in \cite[Section~IV.7]{T}, we get
\begin{equation*}
\De_{n}= A_{n}+2 \re \left\{ \overline{b_{n}}B_{n}\right\}
-\De_{n-2}\left\vert b_{n}\right\vert ^{2},
\end{equation*}%
where $A_{n}$ is real and $B_{n}$ is complex:%
\begin{eqnarray*}
A_{n} &=&\det \left[
\begin{array}{ccccc}
2b_{0} & b_{1} & \cdots & b_{n-1} & 0 \\
\overline{b_{1}} & 2b_{0} & \cdots & b_{n-2} & b_{n-1} \\
\vdots & \vdots & \ddots & \vdots & \vdots \\
\overline{b_{n-1}} & \overline{b_{n-2}} & \cdots & 2b_{0} & b_{1} \\
0 & \overline{b_{n-1}} & \cdots & \overline{b_{1}} & 2b_{0}%
\end{array}%
\right] , \\
B_{n} &=&\left( -1\right) ^{n}\det \left[
\begin{array}{cccc}
b_{1} & \cdots & b_{n-1} & 0 \\
2b_{0} & \cdots & b_{n-2} & b_{n-1} \\
\vdots & \ddots & \vdots & \vdots \\
\overline{b_{n-2}} & \cdots & 2b_{0} & b_{1}%
\end{array}%
\right] ,
\end{eqnarray*}
while the coefficient of $|b_n|^2$ is $-\De_{n-2}$, since deleting the first and last rows and columns of $H_n$ yields $H_{n-2}$.

If $H_{n-1}$ is singular, then $b_0$, \ldots, $b_{n-1}$ already determine $g$ uniquely by Theorem~\ref{thm-CT}, and $D_b$ and $D_a$ reduce to single points. In this case the remaining assertions are immediate, since $a_n$ is real for a normalized extremal function. From now on we assume that $H_{n-1}$ is negative definite (so that, in particular, $(-1)^{n} \De_{n-1} > 0$ and $\De_{n-2}\ne 0$).

Completing the square, we obtain
\begin{eqnarray} \label{eqn-det-sq-compl}
 \De_{n} &=&A_{n}+2 \re \left\{ \overline{b_{n}}B_{n}\right\}
 -\De_{n-2}\left\vert b_{n}\right\vert ^{2} \nonumber \\
&=& -\De_{n-2}\left[ \left\vert b_{n}\right\vert ^{2}-2 \re \left\{ \overline{%
b_{n}}\frac{B_{n}}{\De_{n-2}}\right\} -\frac{A_{n}}{\De_{n-2}}\right] \nonumber \\
 &=& -\De_{n-2}\left[ \left\vert b_{n}-\frac{B_{n}}{\De_{n-2}}\right\vert ^{2}-\frac{%
\left\vert B_{n}\right\vert ^{2}+A_{n}\De_{n-2}}{\De_{n-2}^{2}}\right]  \nonumber
 \\
&=& -\De_{n-2}\left[ \left\vert b_{n}-\frac{B_{n}}{\De_{n-2}}\right\vert ^{2}-
\left( \frac{\De_{n-1}}{\De_{n-2}}\right)^{2}\right],
\end{eqnarray}
where in the last step we used the identity
$\left\vert B_{n}\right\vert ^{2}+A_{n}\De_{n-2} = \De_{n-1}^{2}$,
which is proved on page 158 of \cite{T}, just below formula (3).

As a consequence, as stated in \cite{T}, we immediately get that the set of values of $b_n$ for which $\De_{n} = 0$ is the circle described in the last line of \eqref{eqn-det-sq-compl}, which we will denote by $C_b$.

Now we depart from \cite{T}. The Schur complement of $H_{n-1}$ in $H_n$ is the scalar $\De_n/\De_{n-1}$, so $H_n$ is negative semidefinite if and only if $\De_n/\De_{n-1}\le 0$. Since $\De_{n-2}/\De_{n-1}<0$, it follows from \eqref{eqn-det-sq-compl} that this condition is equivalent to
\[
 \left|b_n-\frac{B_n}{\De_{n-2}}\right|\le \left|\frac{\De_{n-1}}{\De_{n-2}}\right|.
\]
Thus the set of values of $b_n$ for which the prescribed coefficients can be extended to those of an admissible exponent is the closed disc $D_b$ bounded by $C_b$. The points on $C_b$ correspond to the candidate functions with exactly $N=n$ atoms.

Recalling \eqref{eqn-polyn-Pn} and \eqref{eqn-rec-rel-Pn}, we write%
\begin{equation}\label{eqn-Pn-star}
a_{n}= a_{0} \left[ b_{n} + P_n^*  (b_1,\ldots,b_{n-1}) \right].
\end{equation}%

This shows that, given $b_0, b_1, ... , b_{n-1}$ (and thus $a_0, ... , a_{n-1}$), the set of possible values of $a_n$ for admissible functions is also a disc, and the set of possible values of $a_n$ for candidate functions is the corresponding circle. More explicitly, in the non-degenerate case the centers of $D_b$ and $D_a$ are
\[
 \frac{B_n}{\De_{n-2}}, \qquad a_0\left[\frac{B_n}{\De_{n-2}}+P_n^*(b_1,\ldots,b_{n-1})\right],
\]
and their radii are $|\De_{n-1}/\De_{n-2}|$ and $a_0|\De_{n-1}/\De_{n-2}|$, respectively.

Finally, assume that $b_0$, \ldots, $b_{n-1}$ are the initial coefficients of the exponent of an extremal function $f$. Given our normalizations for $f$ (namely $a_0, a_n > 0$), the circle for $a_n$ (call it $C_a$) has to intersect the real axis. Since we are maximizing $\re (a_n)$, this maximum clearly occurs at the rightmost point of $C_a$. So, for our extremal function $f$, $a_n > 0$ is the rightmost point of $C_a$, and thus $C_a$ is centered on the real line. This further implies, from \eqref{eqn-Pn-star}, that $b_n$ is also the rightmost point of $C_b$.
\end{proof}
We remark that equation \eqref{eqn-det-sq-compl} also appears in MacDonald's thesis work.

\subsection{A basic coefficient inequality}
 \label{subsect-coeff-ineq}
We first recall an inequality which is valid for all holomorphic self-maps of the disc. It follows directly by applying the Schwarz--Pick lemma to the function $H$ associated with the Wiener symmetrization. If $f(z)=\sum_{k=0}^\infty a_kz^k$ is analytic in $\D$ and $|f|\le 1$ there, then
\begin{equation}
 |a_n|\le 1-|a_0|^2, \qquad n\ge 1.
 \label{eqn-SPW}
\end{equation}
For an admissible function normalized so that $a_0=e^{-t}$, \eqref{eqn-SPW} reads $|a_n|\le 1-e^{-2t}$.
\par
An immediate consequence of \eqref{eqn-bk} is the identity
\begin{equation}
 2t-\re b_n=\int_{\T}|1+\a^n|^2\,d\mu(\a)\ge 0,
 \label{eqn-dist}
\end{equation}
which follows by integrating $|1+\a^n|^2=2+2\re\a^n$ and using \eqref{eqn-bk}.
\par
Our estimates below depend on $n$ and are clearly still far from the desired optimal value $a_0=1/e$. The resulting bounds for $a_n$ are weaker than the universal bounds obtained by Horowitz and Ermers for $n\ge 3$ (and weaker than that of Ermers also for $n=2$), but the estimates deserve to be recorded. We have not found this explicit lower bound for $a_0$ depending only on $n$ in the earlier literature; however, the same result has also been obtained independently by MacDonald in \cite{M1}. Our proof is slightly different from his. In the opposite direction, MacDonald proves in \cite{M2} that $a_0\le 1/e$ for every extremal function.
\begin{prop}\label{prop-a0-lower}
Every extremal function $f$ of the form \eqref{eqn-exp-depend} and normalized as in \eqref{eqn-extr-ref} satisfies $a_0\ge e^{-2n}$. Hence,
\[
 |a_n| \le 1 - e^{-4 n}
\]
for all $n\ge 1$ and for the coefficients of every admissible function. \end{prop}
\begin{proof}
Let $f$ be extremal and consider the dilations $f_r(z)=f(rz)$, $0<r<1$. Note that each such function is bounded (since it is analytic on a larger disc) and non-vanishing in $\D$. Since $f$ is nonconstant, the maximum modulus principle gives $|f_r(z)|<\|f_r\|_\infty$ in $\D$. Hence the normalized function $f_r/\|f_r\|_\infty$ belongs to $\cb_\ast$ and is, thus, in competition with $f$. By comparing the $n$-th coefficients, we obtain $|a_n(f_r)|\le \|f_r\|_\infty |a_n (f)|$,
which readily yields
\begin{equation}
 r^n \le \|f_r\|_\infty.
 \label{eqn-dilat-ineq}
\end{equation}
One can obtain a bound for $\|f_r\|_\infty$ either by Harnack's inequality or, equivalently, directly from the structure of $f$ given by \eqref{eqn-struct}: since
\[
 \re \frac{\a_j z + 1}{\a_j z - 1} = - \frac{1 - | z|^2}{|\a_j z - 1|^2} \le - \frac{1 - r^2}{(1+r)^2} = - \frac{1 - r}{1+r}
\]
when $|z| = r$, we obtain
\[
 |f_r(e^{i\t})| \le e^{- \sum_{j=1}^N r_j \frac{1 - r}{1+r}} = e^{b_0 \frac{1 - r}{1+r}} = a_0^{\frac{1 - r}{1+r}}
\]
Taking the maximum over $\t$ and combining this with \eqref{eqn-dilat-ineq}, we obtain $r^n \le a_0^{\frac{1 - r}{1+r}}$. Taking logarithms, this yields 
\[
 n (1+r)\,\frac{\log r}{1-r} \le \log a_0.
\]
Letting $r\to 1^{-}$, we obtain $-2n\le \log a_0$, which is the desired inequality.
\par
For any extremal function, \eqref{eqn-SPW} yields $M_n = a_n \le 1-a_0^2 \le 1-e^{-4n}$, and the statement follows since  $|a_n(f)|\le M_n$ for every $f\in\cb_\ast$.
\end{proof}

The above idea of differentiating the dilations $f_r$ has also been used successfully in the proof of \cite[Theorem~2.1]{L}.

\subsection{Exponential maximality condition for the candidate functions}
 \label{subsect-exp-max-cand}
In this subsection we investigate what we could call the \textit{exponential maximality condition\/}: $\re b_n=2|b_0|$.
\par
Let $f$ and $g$ be as in formula \eqref{eqn-exp-depend}. If $f$ is extremal, we know by Theorem~\ref{thm-coeff-ineq-eq} that $a_n\ge 2 a_0$ and that equality implies that $f=F_n$, the purported extremal function. On the other hand, for any admissible exponent $g$ we know that $\re b_n \le 2 |b_0|$ by \eqref{eqn-dist}. Recall that we are using the term \textit{candidate function} for any inner function with $N\le n$ atoms as in representation \eqref{eqn-struct}. A naive question is whether, for a candidate function, equality in the last inequality implies the same conclusion. This is easily seen to be false, as will be shown in this subsection. However, for extremal functions and under some additional assumptions, the conclusion does follow.
\par
Our first idea is basically to extend the list of equivalences in the main theorem of \cite{MSUV}, as expressed by
Theorem \ref{thm-more-equiv} below. It offers a stronger version of the implication (m) $\Rightarrow$ (c) in the theorem of \cite{MSUV} mentioned above -- and more. The following rather obvious statement will also be helpful in what follows.
\par\medskip
\begin{prop} \label{prop-elem-equiv}
Let $f$ be a candidate function, that is, one with representation \eqref{eqn-struct}.
\par
Under the assumption that $N=n$, the condition  $\re b_n = 2 |b_0|$ is equivalent to the condition that $\{\a_1,\ldots,\a_n\}$ coincides with the set of all $n$-th roots of $-1$.
\par
Under the assumption that $N=n$, the condition $|b_n| = 2 |b_0|$ is equivalent to the condition that $\{\a_1,\ldots,\a_n\}$ coincides with the set of all $n$-th roots of some complex number $\a$ such that $|\a|=1$.
\end{prop}
\begin{proof}
Assume that $\re b_n = 2 |b_0|$. Then, in view of \eqref{eqn-b-coeffs}, equality must hold in the obvious chain of inequalities
$$
 \re b_n \le 2 \left|\sum_{j=1}^n r_j \a_j^n\right| \le 2 \sum_{j=1}^n r_j = 2 |b_0|. $$
Then $|\a_j^n|=1$ for all $j$, $1\le j\le n$, and all $\a_j^n$ have the same argument. Hence all $\a_j^n$ are equal (say, to some $\a$ of modulus one) and it follows that the numbers $\a_j$ are a permutation of the $n$-th roots of $\a$. Since
$$
 -2 \sum_{j=1}^n r_j \re  \a = -2 \re  \sum_{j=1}^n r_j \a_j^n = \re  b_n = 2 |b_0| = 2 \sum_{j=1}^n r_j,
$$
it follows that $\re \a=-1$ and, thus, $\a=\a_j^n=-1$.
\par
The converse is obviously true by \eqref{eqn-b-coeffs} since $b_0<0$.
\par
The analysis is analogous for $|b_n|$, with the obvious modifications.
\end{proof}
Note also that identity \eqref{eqn-dist} shows that for any candidate function, regardless of whether $N=n$, the condition $\re b_n=2|b_0|$ is equivalent to $\a_j^n=-1$ for every $j=1,\ldots,N$.
\par
It is convenient to note at this point that for a candidate function  $f$, without the assumption that $f$ is extremal, neither does $N=n$ imply the condition $\re b_n=2|b_0|$ nor the other way around, as the following examples show.

\begin{ex} \label{ex-1}
The assumption $\re b_n = 2 |b_0|$ for a candidate function does not imply the conclusion  $N=n$. For example, if
$$
 f=e^g, \qquad g(z) = - \frac{1+iz}{1-iz} = -1 - 2 i z + 2 z^2 + \ldots,
$$
already for $n=2$ we have $\re b_2 = 2 = 2 |b_0|$ and $f$ is a singular inner function with only $N=1$ atom, fewer than $n=2$. Note that, of course, the above function $f$ is only a candidate function but not an extremal function for $n=2$ (as can be seen by computing its second Taylor coefficient).
\end{ex}

\begin{ex} \label{ex-2}
The assumption $N=n$ imposed on a candidate function does not imply the conclusion $\re b_n = 2 |b_0|$ either. For example, take again $n=2$. The $3\times 3$ matrix $H_2$ in \eqref{eqn-Hn} associated with $b_0=-1$, $b_1=-\sqrt{3}$, $b_2=-1$, namely,
$$
 H_2=\begin{bmatrix}
 -2 & -\sqrt{3} & -1
\\
 -\sqrt{3} & -2 & -\sqrt{3}
\\
 -1 & -\sqrt{3} & -2
\end{bmatrix},
$$
is readily seen to be negative semidefinite: its principal minors of order one are all equal to $-2$, those of order two are $1$, $3$, and $1$, and its determinant is zero. Thus all principal minors of $-H_2$ are non-negative, so $-H_2$ is positive semidefinite; moreover, $H_2$ has rank two. In view of Theorem~\ref{thm-CT} in Subsection~\ref{subsect-coeff-region} above (see also \cite[Theorems~IV.~22-24]{T}), there is exactly one choice of the remaining coefficients of the Taylor series
$$
 g(z) = - (1 + \sqrt{3} z + z^2 + \ldots )
$$
for which $g$ has negative real part in the disc. The function $f=e^g$ obtained in this way is a candidate function with two atoms ($N=2=n$), again by Theorem~\ref{thm-CT}. However,  $b_n=-1=b_0$, hence the condition $\re b_n = 2 |b_0|$ clearly fails. Again, a direct computation shows that $f=e^g$ cannot be an extremal function for the second coefficient.
\par
Alternatively, another example can be produced by taking $n=2$ and considering two atoms positioned at $1$ and $i$ (or in any other non-antipodal position) with arbitrary positive masses. Then it is straightforward to check that the exponential maximality condition fails and $f=e^g$ cannot be extremal for the second coefficient either.
\end{ex}
\par

\subsection{Equivalent forms of the conjecture and the maximum number of atoms}
 \label{subsect-equiv-conject}
If we assume that $f$ is extremal rather than being just a candidate function, we can say a lot more than in Proposition~\ref{prop-elem-equiv}. Our next result improves upon condition (m) in the main theorem of \cite{MSUV}. In order to make the comparison easier, we remind the reader that, under the hypotheses and notation of Theorem~\ref{thm-more-equiv} below, condition (m) in \cite[Theorem~1]{MSUV} was formulated as follows:
\begin{itemize}
\item[(m)]
$\re b_n=2 |b_0|$, $N=n$, and $r_1=r_2=\ldots =r_n$
\end{itemize}
and was shown to be equivalent to $f=F_n$.
\par
Condition (c) below dispenses with the assumption that all the masses $r_j$ are equal, and in (d) we can even replace $\re b_n$ by $|b_n|$. Condition (g) allows $P$ to take the same purely imaginary value at all $n$ points $\a_j$; when this value is zero, we are in the situation of condition (h) in \cite[Theorem~1]{MSUV}. In view of Proposition~\ref{prop-var-imagin}~\ref{prop-var-imagin:a} with $u=g$, condition (h) below is just a reformulation of condition (j) in \cite[Theorem~1]{MSUV}, for which we give a short direct argument. We recall at this point that every extremal function for the problem \eqref{eqn-extr-ref} must be of the form \eqref{eqn-struct}; it is also important to keep in mind the notation defined in \eqref{eqn-exp-depend} and \eqref{eqn-polynom}.
\par
The recent progress by Lei and Zhang \cite{LZ}, if confirmed, would show that, if $N=n$ for every extremal function, then the Krzy\.z conjecture holds (and Zhang's work \cite{Z} would show even more). Since our result stated below is weaker, this section will perhaps mainly be of interest for the methods employed, which are quite different from those in \cite{LZ}.
\par
\begin{thm} \label{thm-more-equiv}
Let $n$ be a fixed positive integer and let $f$ be an extremal function for \eqref{eqn-extr-ref}, assuming the notation in \eqref{eqn-exp-depend} and \eqref{eqn-struct}. Then the following statements are equivalent:
\begin{itemize}
\item[(a)]
$f(z)=e^{\frac{z^n-1}{z^n+1}}$.
\item[(b)]
$N=n$, $b_n=2$, and $b_0=-1$.
\item[(c)]
$N=n$ and $\re b_n = 2 |b_0|$.
\item[(d)]
$N=n$ and $|b_n| = 2 |b_0|$.
\item[(e)]
$N=n$ and the set $\{\a_1,\ldots,\a_n\}$ coincides with the set of all $n$-th roots of some number $\a$ of modulus one.
\item[(f)]
$N=n$, the set $\{\a_1,\ldots,\a_n\}$ coincides with the set of all $n$-th roots of some number $\a$ of modulus one and, moreover,  $\re P(\a_k)=0$ for each $k\in\{1,2,\ldots,n\}$.
\item[(g)]
$N=n$ and $P(\a_j) = iA$ for some fixed $A \in \R$ and all $j\in\{1,2,\ldots,n\}$.
\item[(h)]
$a_n b_0 + a_0 \re b_n \ge 0$.
\end{itemize}
\end{thm}

The following auxiliary statement will be useful in the proof of Theorem~\ref{thm-more-equiv}.
\begin{lem}\label{lem-remark-P}
Let $P(z)= c_n z^n + \cdots + c_0$ be a complex polynomial of degree $n$ with $c_n > 0$ and $\re P>0$ in $\D$. Assume that there exist $A\in\R$ and $n$ pairwise distinct points $\a_1$, \ldots, $\a_n$ of $\T$ such that $P(\a_j)=iA$ for all $j$. Then the points $\a_j$ are equidistributed, \textit{i.e.\/}, there exists $B$ such that $\a_j^n=B$ for all $j$.
\end{lem}
\begin{proof}
We give two proofs since we feel that  both methods of proof are of interest.
\par
\underline{First proof}. By taking $Q(z) = P(z) - iA$, we see that $\{ \alpha_j \}_{j=1}^n$ is the complete set of roots of $Q$. Then $Q(z) = c_n \prod_{j=1}^n (z - \alpha_j)$. Let $\alpha_j  = e^{i \theta_j}$.  For an analytic function $f$, define the operator
\[
 Tf(z) = i z f^\prime (z).
\]
As was observed before, by the chain rule, we have $\frac{d}{d\t} Q(e^{i\t}) = i e^{i\t} Q^\prime (e^{i\t})$. Thus, the vector tangent to $Q(\partial \mathbb{D})$ at $Q(\alpha_j)$ is $TQ(\alpha_j)$. Note that
$$
 \displaystyle Q'(z) = c_n \sum_{k=1}^n \ \prod_{ \substack{ 1 \leq j \leq n \\ j \neq k } }  (z - \alpha_j).
$$
Then
\[
 TQ(\alpha_j) = c_n i \alpha_j  \ \prod_{ \substack{ 1 \leq k \leq n \\ j \neq k } }  (\alpha_j - \alpha_k).
\]
Note that, for all $j$, $Q'(\alpha_j) \neq 0$ since $Q$ has no multiple roots, and all the vectors $TQ(\alpha_j)$ are parallel for all $j$ (actually all of them are vertical, since $\re Q>0$ in $\D$ and $Q(\alpha_j) = 0$ for all $j$, but parallel will do for our purposes), \textit{i.e.\/}, all the arguments of $TQ(\alpha_j)$ are equal modulo $\pi$ for all $j$. Since $c_n$ is a constant factor and we are only interested in the vectors $TQ(\alpha_j)$ being parallel, we can assume without loss of generality in the rest of this proof that $c_n = 1$.

Note that $\alpha_j-\alpha_k = 2i\sin\left(\frac{\theta_j-\theta_k}{2}\right)
e^{i(\theta_j+\theta_k)/2}$,
and thus the argument of $(\alpha_j - \alpha_k)$ is (modulo $\pi$) equal to $ \left(  \frac{ \theta_j  + \theta_k}{2} - \frac{\pi}{2} \right)$. So, modulo $\pi$, we have that
$$
 \arg (TQ(\alpha_j)) = \frac{\pi}{2} + \theta_j + \sum_{ \substack{ 1 \leq k \leq n \\ j \neq k } }  \left(  \frac{ \theta_j  + \theta_k}{2} - \frac{\pi}{2} \right) = -(n-2)\frac{\pi}{2} + \frac{ \sum_{k=1}^n  \theta_k }{2} + \frac{n \theta_j}{2} \ .
$$

Thus, $\arg (TQ(\alpha_j)) = \arg (TQ(\alpha_k))$ (modulo $\pi$) if and only if $ \frac{n \theta_j}{2} =  \frac{n \theta_k}{2}$ (modulo $\pi$), \textit{i.e.\/} if and only if $\theta_j = \theta_k + \frac{2\pi m}{n}$ (modulo $2\pi$), for some integer $m$ with $0 \leq m \leq n-1$. Since there are $n$ different $\alpha_j$'s, we conclude that the $\alpha_j$'s are equidistributed.
\par\medskip
\underline{Second proof}. In this shorter proof there is no need to assume that $c_n >0$, nor that the points $\a_j$ are distinct (although we need to assume that the sum of their multiplicities is $n$).

As in the first proof, the polynomial $Q(z)=P(z)-iA=c_n\prod_{j=1}^n(z-\a_j)$ has all its $n$ zeros on the unit circle; let $q_0=Q(0)$. We have $|q_0|=|c_n|\prod_{j=1}^n|\a_j|=|c_n|$. On the other hand, averaging the non-negative values of $\re Q$ at the $n$-th roots of $-|c_n|/c_n$ gives $\re q_0\ge |c_n|$. Hence $\re q_0=|q_0|=|c_n|$. After a suitable rotation in the argument of $Q$, we can now argue as in the proof of (a) $\Rightarrow$ (b) in \cite[Theorem~1]{MSUV} to get that all the intermediate coefficients of $Q$ vanish. Thus $Q(z)=q_0+c_nz^n$, which gives the desired result.
\end{proof}
\par
We now have all the ingredients needed to prove Theorem~\ref{thm-more-equiv}.
\par
\begin{proof}[Proof of Theorem~\ref{thm-more-equiv}]
It suffices to prove the chain of implications (a) $\Rightarrow$ (b) $\Rightarrow$ (c) $\Rightarrow$ (d) $\Rightarrow$ (e) $\Rightarrow$ (f) $\Rightarrow$ (a), and (a) $\Rightarrow$ (g) $\Rightarrow$ (d), and  (a) $\Rightarrow$ (h) $\Rightarrow$ (a).
\par\medskip
\fbox{(a) $\Rightarrow$ (b):} \ We see directly from the Taylor series expansion of $g$ that $b_n=2$, $b_0=-1$, and $N=n$.
\par\medskip
\fbox{(b) $\Rightarrow$ (c):} \ Obvious.
\par\medskip
\fbox{(c) $\Rightarrow$ (d):} \ Clear since $\re b_n\le |b_n|$, and, by Carath\'eodory's lemma, $|b_n| \le 2 |b_0|$.
\par\medskip
\fbox{(d) $\Rightarrow$ (e):} \ This is part of Proposition~\ref{prop-elem-equiv}.
\par\medskip
\fbox{(e) $\Rightarrow$ (f):} \
Follows directly from Proposition~\ref{prop-polyn}~\ref{prop-polyn-b}; see also \cite[Proposition~3]{MSUV}.
\par\medskip
\fbox{(f) $\Rightarrow$ (a):} \ While this can be proved by an appeal to the Fej\'er-Riesz lemma as in \cite[Theorem~1]{MSUV}, we give here a simple argument based on Theorem~\ref{thm-coeff-ineq-eq}.
\par
By assumption, $N=n$, $\a_k^n= \a$ with $|\a| = 1$ and also $\re P(\a_k)=0$ for each $k\in\{1,2,\ldots,n\}$. Summing up over all $k$, we obtain
\begin{eqnarray*}
 0 & = & \sum_{k=1}^n \re  \left\{ a_n + 2 a_{n-1} \a_k + \ldots + 2 a_1 \a_k^{n-1} + 2 a_0 \a_k^n \right\}
\\
 & = & n a_n + 2 \re  \left\{a_{n-1} \sum_{k=1}^n \a_k \right\} + \ldots + 2 \re  \left\{a_1 \sum_{k=1}^n \a_k^{n-1} \right\} + 2 n a_0 \re\a
\\ & = & n a_n + 2 n a_0 \re\a
\end{eqnarray*}
by elementary finite geometric sums. From here it follows that $a_n = - 2 a_0 \re\a$. Since $a_n\ge 2a_0>0$ by Theorem~\ref{thm-coeff-ineq-eq}~\ref{thm-coeff-ineq-eq-a}, we get $\re\a\le -1$, and since $|\a|=1$,
necessarily $\a = -1$ and $a_n =  2 a_0$. Then Theorem~\ref{thm-coeff-ineq-eq}~\ref{thm-coeff-ineq-eq-a-b} implies that $f=F_n$.
\par\medskip
\fbox{(a) $\Rightarrow$ (g):} \ If $f=F_n$, then $N=n$, the atoms $\a_j$ are the $n$-th roots of $-1$, and $a_0=1/e$, $a_1=\ldots=a_{n-1}=0$, $a_n=2/e$. Hence $P(z)=\frac{2}{e}(1+z^n)$, so that $P(\a_j)=0$ for all $j$, and (g) is satisfied with $A=0$.
\par\medskip
\fbox{(g) $\Rightarrow$ (d):} \
If $A=0$, then (g) $\Rightarrow$ (a) follows from the implication (h) $\Rightarrow$ (c) in Theorem~1 in \cite{MSUV}. In the general case, by Lemma \ref{lem-remark-P}, the $\a_j$ are equidistributed. Then $|b_n| = 2|b_0|$, \textit{i.e.\/}, we get equality in Carath\'eodory's lemma, which, together with $N=n$, is condition (d).
\par\medskip
\fbox{(a) $\Rightarrow$ (h):} \ If (a) is satisfied, then $a_n = \frac{2}{e}$, $a_0 =  \frac{1}{e}$, $b_0 = -1$ and $b_n = 2$, so (h) holds.
\par\medskip
\fbox{(h) $\Rightarrow$ (a):} \ Since condition (h) reads $\re (a_n b_0 + a_0 b_n) \ge 0$, we get, by Carath\'eodory's lemma and our normalization, $ |b_0| a_n \le \re (a_0 b_n) \le 2 |b_0| a_0$, which implies that $a_n \le 2 a_0$ (since $b_0 \neq 0$), and thus by Theorem~\ref{thm-coeff-ineq-eq} we obtain $a_n = 2 a_0$ and hence $f=F_n$.
\end{proof}
\par
Employing different methods, MacDonald proves in \cite{M1} that if $f$ is extremal and $\re P$ vanishes at $n$ distinct points of $\T$, then $|b_n|\le 2$, with equality if and only if those points are  equidistributed. He also obtains an explicit formula for $a_n/a_0$ in terms of the elementary symmetric polynomials in those points. When $N=n$, the points in question are precisely the $\a_j$. His formula then also yields (e) $\Rightarrow$ (a) in Theorem~\ref{thm-more-equiv}, since in the case of equidistributed points all the elementary symmetric polynomials of degrees $1,\ldots,n-1$ vanish and the formula reduces to $a_n=2a_0$.

\subsection*{AI disclosure}
This project was started more than 10 years ago by the last four authors listed, even before their paper \cite{MSUV} was published, and well before the most recent advances in AI. The original mathematical arguments in this paper are due to the authors. Once our first draft  was ready, Claude Opus~5.5 (Anthropic) and then ChatGPT Sol~6.2 (OpenAI) were used in proofreading, checking the arguments and the references, and organizing the material.

\subsection*{Acknowledgments}
Efraimidis, Llinares, Uriarte-Tuero and Vukoti\'c are partially supported by PID2025-168349NB-I00 funded by MICIU, Spain /AEI /10.13039/501100011033 / FEDER, UE (ERDF funds, EU).

Llinares is, additionally, partially supported by PID2024-160326NA-I00, also  from MICIU, Spain /AEI /10.13039/501100011033 / FEDER, UE (ERDF funds, EU). \par
Both Efraimidis and Llinares are partially supported by CIGE/2026/195 from Conselleria d'Edu\-caci\'o, Cultura i Universitats, Generalitat Valenciana, Spain.

Mart\'\i n is supported by PID2024-160185NB-I00 by MICIU/AEI/10.13039/501100011033 and by FEDER, UE (ERDF funds, EU).

Uriarte-Tuero is also partially supported by an NSERC Discovery Grant, Canada.

\end{document}